\documentclass[conference]{IEEEtran}
\IEEEoverridecommandlockouts

\usepackage[english]{babel}
\usepackage{cite}
\usepackage{amsmath,amssymb,amsfonts,mathtools}
\usepackage{algorithmic}
\usepackage{graphicx}
\usepackage{tikz}
\usepackage{subfig}
\usepackage{pgfplots}
\usepackage{textcomp}
\usepackage{xcolor}
\def\BibTeX{{\rm B\kern-.05em{\sc i\kern-.025em b}\kern-.08em
    T\kern-.1667em\lower.7ex\hbox{E}\kern-.125emX}}

\usepackage{amsthm}

\theoremstyle{definition}
\newtheorem{thm}{Theorem}

\newtheorem{lem}[thm]{Lemma}
\newtheorem{cor}[thm]{Corollary}

\begin{document}

\title{Equilateral sets in product spaces
\thanks{Supported by the Austrian Science Fund (FWF) 10.55776/PAT1173425.}
}

\author{\IEEEauthorblockN{Nicolas Nagel}
\IEEEauthorblockA{\textit{Institute of Financial Mathematics and Applied Number Theory} \\
\textit{JKU Linz}\\
Linz, Austria \\
0009-0004-3362-3543}
}

\maketitle

\begin{abstract}
This paper introduces a general framework for the notion of equilateral sets in a product sense. Applying this to the torus yields minimizing point configurations for periodic $L_2$-discrepancy or more general tensor product energies. We also give a new construction of such sets by combining net and lattice techniques from the theory of quasi-Monte Carlo integration.
\end{abstract}

\begin{IEEEkeywords}
Equilateral sets, product spaces, net-lattice construction, periodic $L_2$-discrepancy, tensor product energy
\end{IEEEkeywords}

\section{Introduction}

Let $\mathbb T^d \coloneqq \mathbb R^d / \mathbb Z^d$ be the $d$-dimensional torus whose elements will be identified with the set of representatives $[0, 1)^d$. We consider the problem of distributing a given number of points as uniformly as possible in $\mathbb T^d$. This is made precise by introducing some notions from \emph{geometric discrepancy theory}, see \cite{DT97, Mat99} for further background. To settle some notation, let $[d] \coloneqq \{1, \dots, d\}$ and $[N]_0 \coloneqq \{0, 1, \dots, N-1\}$ for $d, N \in \mathbb N$ (and with $[0]_0 \coloneqq \emptyset$).

For $x, y \in \mathbb T$, define the \emph{periodic interval} with possible wrap-around by
$$
[x, y) \coloneqq \begin{cases}
	[x, y), & x < y, \\
	[0, y) \cup [x, 1), & x \geq y
\end{cases}
$$
and the \emph{periodic box} by $[\boldsymbol x, \boldsymbol y) \coloneqq [x_1, y_1) \times \dots \times [x_d, y_d)$ for $\boldsymbol x = (x_1, \dots, x_d), \boldsymbol y = (y_1, \dots, y_d) \in \mathbb T^d$. The \emph{discrepancy function} $D_{\mathcal P}$ of a finite multiset $\mathcal P = \{\boldsymbol x^0, \boldsymbol x^1, \dots, \boldsymbol x^{N-1}\} \subseteq \mathbb T^d$ (which commonly is just a set) is defined as
\begin{align*}
	D_{\mathcal P}(\boldsymbol x, \boldsymbol y) \coloneqq \frac1N \#\{k \in [N]_0: \boldsymbol x^k \in [\boldsymbol x, \boldsymbol y)\} - |[\boldsymbol x, \boldsymbol y)|,
\end{align*}
where $|B|$ denotes the Lebesgue-measure of a measurable $B \subseteq \mathbb T^d$. It compares the ``empirical measure'' of a periodic box with its ``true measure''. We will aim to minimize the $L_2$-norm
$$
L_2^{\text{per}}(\mathcal P) \coloneqq \left(\int_{\mathbb T^d} \int_{\mathbb T^d} D_{\mathcal P}(\boldsymbol x, \boldsymbol y)^2 \, \mathrm d \boldsymbol x \, \mathrm d \boldsymbol y\right)^{1/2},
$$
called the \emph{periodic $L_2$-discrepancy} of $\mathcal P$. This quantity is equivalent to the worst-case error of the quasi-Monte Carlo integration algorithm over a certain periodic Sobolev space, see \cite{BNR26, Dic07, Nag26} for details.

By the \emph{Warnock-type formula} \cite{HKP21}
\begin{align*}
	& L_2^{\text{per}}(\mathcal P)^2 \\
	= & -\frac1{3^d} + \frac1{N^2} \sum_{k, \ell = 0}^{N-1} \prod_{i=1}^d \left(\frac12 - |x^k_i-x^\ell_i| + |x^k_i-x^\ell_i|^2\right),
\end{align*}
we may equivalently minimize the \emph{tensor product energy}
\begin{align}\label{eq:tensor_prod_energy}
	E_d(\mathcal P) \coloneqq \sum_{\substack{k, \ell = 0 \\ k \neq \ell}}^{N-1} \prod_{i=1}^d f(x^k_i-x^\ell_i),
\end{align}
where the \emph{potential} $f(t) = 1/2 - t + t^2$ is a $1$-periodic and symmetric function (i.e. $f(t) = f(1-t)$) for $t \in \mathbb T$. It is elementary to show, see \cite{BNR26, BHS12}, that in the one-dimensional case the functional $E_1(\mathcal P)$ is minimized by the \emph{equispaced points}
$$
\Xi_N \coloneqq \left\{0, \frac1N, \dots, \frac{N-1}N\right\} \subseteq \mathbb T
$$
among all $N$-point configurations in $\mathbb T$. In fact, this holds more generally for all potentials $f$ which are symmetric in the above sense and decreasing and convex on the interval $[0, 1/2]$.

With the \emph{geodesic distance}
$$
\delta(x, y) \coloneqq \min\{|x-y|, 1-|x-y|\}
$$
for $x, y \in \mathbb T$, the interaction $\prod_{i=1}^d f(x_i-y_i)$ between $\boldsymbol x, \boldsymbol y \in \mathbb T^d$ only depends on the $d$-element multiset
$$
\bar\delta(\boldsymbol x, \boldsymbol y) \coloneqq \{\delta(x_i, y_i): i \in [d]\}.
$$
This is the framework as considered in \cite{BNR26}, where it was also shown that \emph{equilateral lifts} of the equispaced points $\Xi_N$ (called \emph{Latin hypercube cube set with a single distance vector} in \cite{BNR26}, we adjusted the nomenclature in accordance with Section \ref{sec:prod}), i.e. point sets of the form
$$
\mathcal P = \left\{\left(\frac{\sigma_1(k)}N, \dots, \frac{\sigma_d(k)}N\right): k \in [N]_0\right\}
$$
with permutations $\sigma_1, \dots, \sigma_d$ of $[N]_0$ such that $\bar\delta(\boldsymbol x, \boldsymbol y) = \bar\delta(\boldsymbol x', \boldsymbol y')$ for all $\boldsymbol x, \boldsymbol y, \boldsymbol x', \boldsymbol y' \in \mathcal P, \boldsymbol x \neq \boldsymbol y, \boldsymbol x' \neq \boldsymbol y'$, minimize $E_d(\mathcal P)$ among all $N$-point sets in $\mathbb T^d$. Interpreting $\bar\delta(\boldsymbol x, \boldsymbol y)$ as a ``multivalued metric'', the last condition means that $\mathcal P$ is an equilateral set in this product sense (compare with \cite{Alo25, GXZ26}).

Constructing equilateral lifts of $\Xi_N$ is a nontrivial task and the focus of this paper. For a given $N \in \mathbb N$, we will be interested in the smallest dimension $d = d(N) \in \mathbb N$ which admits such a set. It was noted in \cite{BNR26} that one always has $(N-1)/2 \leq d \leq (N-1)!$, the lower bound being attainable via a certain lattice construction if $N$ is an odd prime (also see \eqref{lat_gen} below). Here we will extend this result to a more abstract setting (described in Section \ref{sec:prod}) and use combinatorial techniques to show that one always has a polynomial upper bound (see Corollary \ref{cor:upper_bound}). As for the concrete case of the torus, we will give a construction (described in Section \ref{sec:net_lat}, see \eqref{eq:construction}) of point sets showing the following result.

\begin{thm}\label{thm:net_lat}
	Let $N = p^n \geq 3$ be a prime power. Then there is an equilateral lift $\mathcal P \subseteq \mathbb T^d$ of $\Xi_N \subseteq \mathbb T$ in dimension
	$$
	d = \frac{N(N-1)}{2p}.
	$$
\end{thm}

\section{General product spaces}\label{sec:prod}

Energy minimization problems (e.g. as in \cite{CK07}) are most intuitively described over metric spaces. However, not all metric axioms are required for that, hence why we give a more general setup. Let $\Omega$ and $\Delta$ be sets with a distinguished element $\mathbb O \in \Delta$, let $u: \Omega \times \Omega \rightarrow \Delta$ with $u(x, x) = \mathbb O$ for all $x \in \Omega$ and let $p: \Delta \rightarrow \mathbb R$. The function $p$ will be called the \emph{potential} and for $\mathcal X = \{x^0, x^1, \dots, x^{N-1}\} \subseteq \Omega$ the \emph{energy} will be given by
$$
E_1(\mathcal X) \coloneqq \sum_{\substack{k, \ell = 0 \\ k \neq \ell}}^{N-1} p\left(u(x^k, x^\ell)\right).
$$
A quadruple $(\Omega, \Delta, u, p)$ of this form will be called an \emph{abstract potential space}. To give some meaning to these symbols, $\Omega$ should be thought of as the ground set (or universe), $\Delta$ as the set of (generalized) distances and $p$ as describing the potential interaction between $x, y \in \Omega$ in dependence on the metric-like value $u(x, y)$. The special symbol $\mathbb O$ should be thought of the ``zero-distance'', although $u(x, y) = \mathbb O$ is allowed to occur for some $x \neq y$. We also allow for the possibility of non-symmetric $u$, i.e. $u(x, y) \neq u(y, x)$ for some $x, y \in \Omega$. In the case of the torus as detailed in the introduction, one should take $\Omega = \mathbb T$, $\Delta = [0, 1/2]$ with $\mathbb O = 0$, $u = \delta$ and $p(u(x, y)) = f(x-y)$.

We next describe an extension to product spaces. Let $(\Omega, \Delta, u, p)$ be an abstract potential space and let $d \in \mathbb N$. Set $\bar\Omega \coloneqq \Omega^d$, $\bar u(\boldsymbol x, \boldsymbol y) \coloneqq \{u(x_1, y_1), \dots, u(x_d, y_d)\}$ the multiset of generalized distances, $\bar\Delta \coloneqq \{\bar u(\boldsymbol x, \boldsymbol y): \boldsymbol x, \boldsymbol y \in \bar\Omega\}$ and
$$
\bar p\left(\bar u(\boldsymbol x, \boldsymbol y)\right) \coloneqq \prod_{i=1}^d p\left(u(x_i, y_i)\right).
$$
Then $(\bar\Omega, \bar\Delta, \bar u, \bar p)$ is again an abstract potential space (with special element $\bar{\mathbb O} = \{\mathbb O, \dots, \mathbb O\} \in \bar\Delta$) and its energy functional, called \emph{tensor product energy} for emphasize, of $\mathcal Y = \{\boldsymbol y^0, \boldsymbol y^1, \dots, \boldsymbol y^{N-1}\} \subseteq \bar\Omega$ is given by
$$
E_d(\mathcal Y) \coloneqq \sum_{\substack{k, \ell = 0 \\ k \neq \ell}}^{N-1} \bar p\left(\bar u(\boldsymbol y^k, \boldsymbol y^\ell)\right).
$$
With $\bar\Omega = \mathbb T^d$ and $\bar u = \bar\delta$, one recovers \eqref{eq:tensor_prod_energy}.

Finally, we come to the problem of minimizing point configurations for tensor product energies. Let $(\Omega, \Delta, u, p)$ be an abstract potential space and for $d \in \mathbb N$ let $(\bar\Omega, \bar\Delta, \bar u, \bar p)$ be the corresponding product space as above. We call $\mathcal Y = \{\boldsymbol y^0, \boldsymbol y^1, \dots, \boldsymbol y^{N-1}\} \subseteq \bar\Omega$ an \emph{equilateral lift} of $\mathcal X = \{x^0, x^1, \dots, x^{N-1}\} \subseteq \Omega$ if there are permutations $\sigma_1, \dots, \sigma_d$ of $[N]_0$ with $y^k_i = x^{\sigma_i(k)}$ for all $i \in [d], k \in [N]_0$ and one has $\bar u(\boldsymbol y^{k_1}, \boldsymbol y^{\ell_1}) = \bar u(\boldsymbol y^{k_2}, \boldsymbol y^{\ell_2})$ for all $k_1, \ell_1, k_2, \ell_2 \in [N]_0, k_1 \neq \ell_1, k_2 \neq \ell_2$. With these notions at hand, the following holds.

\begin{thm}
	Let $(\Omega, \Delta, u, p)$ be an abstract potential space and for $d \in \mathbb N$ let $(\bar\Omega, \bar\Delta, \bar u, \bar p)$ be the corresponding product space. Assume that $p: \Delta \rightarrow (0, \infty)$ and set $q \coloneqq \log p: \Delta \rightarrow \mathbb R$. If $\mathcal X = \{x^0, x^1, \dots, x^{N-1}\} \subseteq \Omega$ minimizes the energy functional $E_1$ with respect to the abstract potential space $(\Omega, \Delta, u, q)$ among all $N$-point multisets in $\Omega$ and $\mathcal Y \subseteq \bar\Omega$ is an equilateral lift of $\mathcal X$, then $\mathcal Y$ minimizes the tensor product energy $E_d$ with respect to $(\bar\Omega, \bar\Delta, \bar u, \bar p)$ among all $N$-point multisets of $\bar\Omega$.
\end{thm}

The proof follows in the same way as the one for \cite[Thm. 2.3]{BNR26} with suitable adjustments for the more general setup as discussed here. Without going into the technicalities, let us just mention that the statement also holds in the case of \emph{singular} potentials, i.e. where $p(\mathbb O) = +\infty$.

\section{General bounds}

Any optimal $\mathcal X \subseteq \Omega, \#\mathcal X = N$ in the above sense may thus be lifted to another optimal $\mathcal Y \subseteq \bar\Omega = \Omega^d$. Given $\mathcal X$, this raises the question which dimensions $d \in \mathbb N$ allow for such an equilateral lift. In particular, what is the smallest feasible $d = d(\mathcal X)$? A lower bound can be obtained from the following result, which follows from a double counting argument analogous to the one in \cite[Lem. 2.2]{BNR26}.

\begin{thm}\label{thm:div_cond}
	Let $(\Omega, \Delta, u, p)$ be an abstract potential space and let $\mathcal X = \{x^0, x^1, \dots, x^{N-1}\} \subseteq \Omega$. Let $\mathcal Y \subseteq \bar\Omega$ be an equilateral lift of $\mathcal X$ in the product space $(\bar\Omega, \bar\Delta, \bar u, \bar p)$ of dimension $d \in \mathbb N$. For any $\rho \in \{u(x^k, x^\ell): k, \ell \in [N]_0, k \neq \ell\}$ it then holds that
	$$
	(N^2-N) \big| d \cdot \#\{(k, \ell) \in [N]_0^2: k \neq \ell, u(x^k, x^\ell) = \rho\}.
	$$
\end{thm}

This shows that any $d$ (in particular also the smallest $d(\mathcal X)$) must satisfy certain divisibility conditions depending on the structure of $\mathcal X$. In the case of the torus with $\mathcal X = \Xi_N \subseteq \mathbb T$ the equispaced points, this is given by
\begin{align}\label{div_torus}
	\frac{N-1}{\gcd(2, N-1)} \Big| d,
\end{align}
see \cite[Eq. (2.3)]{BNR26}.

Upper bounds $d(\mathcal X) \leq D$ require the existence of an equilateral lift in the $D$-dimensional space $\Omega^D$. The following combinatorial framework gives a polynomial upper bound on $d(\mathcal X)$ depending only on $N = \#\mathcal X$. For $N \in \mathbb N$, the permutations $\sigma_1, \dots, \sigma_D$ of $[N]_0$ are called \emph{$2$-wise} if for all $k_1, \ell_1, k_2, \ell_2 \in [N]_0, k_1 \neq \ell_1, k_2 \neq \ell_2$ one has
$$
\#\{i=1, \dots, D: \sigma_i(k_1) = k_2, \sigma_i(\ell_1) = \ell_2\} = \frac D{N(N-1)}.
$$
Comparing this with the definition of an equilateral lift, the following is an immediate consequence.

\begin{lem}\label{lem:2_wise_equilat}
	Let $(\Omega, \Delta, u, p)$ be an abstract potential space and let $\mathcal X = \{x^0, x^1, \dots, x^{N-1}\} \subseteq \Omega$. If $\sigma_1, \dots, \sigma_D$ are $2$-wise permutations of $[N]_0$, then
	$$
	\mathcal Y = \left\{(x^{\sigma_1(k)}, \dots, x^{\sigma_D(k)}): k \in [N]_0\right\}
	$$
	is an equilateral lift of $\mathcal X$ in the product space $(\bar\Omega, \bar\Delta, \bar u, \bar p)$ of dimension $D$.
\end{lem}

For certain $N$, such as prime powers, small sets of $2$-wise permutations over $[N]_0$ may be constructed via special matrix groups over finite fields, see e.g. \cite{FPY13}. As for general $N$, let us note the following result which is part of \cite[Thm. 1.6]{KLP17} with explicit constants.

\begin{thm} \label{thm:2_wise_bound}
	For any $N \in \mathbb N$ there are $D = O(N^{24} (\log N)^6)$  $2$-wise permutations over $[N]_0$.
\end{thm}

The method is of probabilistic nature and does not given an effective construction of such $2$-wise permutations (the recent AI-assisted working paper \cite{Yu26} claims to provide a constructive approach with a polynomial upper bound). The bound is also likely far from optimal. It is, however, a polynomial bound beating the trivial bound $D \leq N!$. By Lemma \ref{lem:2_wise_equilat} we thus also get the following.

\begin{cor}\label{cor:upper_bound}
	Let $(\Omega, \Delta, u, p)$ be an abstract potential space and let $\mathcal X \subseteq \Omega, \#\mathcal X = N$. There is a $D = O(N^{24} (\log N)^6)$ such that the corresponding product space $(\bar\Omega, \bar\Delta, \bar u, \bar p)$ of dimension $D$ contains an equilateral lift $\mathcal Y \subseteq \bar\Omega$ of $\mathcal X$.
\end{cor}

\section{Net-lattice construction}\label{sec:net_lat}

Let us now return to the specific setting of the torus. The aim is to construct an equilateral lift $\mathcal P \subseteq \mathbb T^d$ of the equispaced points $\Xi_N \subseteq \mathbb T$ with $d = d(N)$ as small as possible. To do so, we will combine two known methods from discrepancy theory: net and lattice constructions (similar to but distinct from the \emph{hybrid point sets} in \cite{Kri12}). Both are special classes of point sets, which we will briefly explain.

Let $N \in \mathbb N$ and $g_1, \dots, g_d \in [N]_0$ with $\gcd(g_1, N) = \dots = \gcd(g_d, N) = 1$. Point sets of the form
$$
\left\{\left(\left\{\frac{g_1 k}N\right\}, \dots, \left\{\frac{g_d k}N\right\}\right): k \in [N]_0\right\} \subseteq \mathbb T^d,
$$
where $\{x\} \coloneqq x - \lfloor x \rfloor$ denotes the fractional part of $x \in \mathbb R$, are called \emph{lattices}. The vector $(g_1/N, \dots, g_d/N)$ is called the \emph{generating vector} of the lattice. Such point sets are a popular choice in many applications, even if there are still many open problems regarding the construction of good generating vectors, see \cite{DKP22} for further background. In \cite[Thm. 2.8]{BNR26} and \cite[Sec. 2.1]{Alo25} it was shown that for prime numbers $N \geq 3$ the lattices generated by 
\begin{align}\label{lat_gen}
	\left(\frac1N, \frac2N, \dots, \frac{(N-1)/2}N\right)
\end{align}
are equilateral lifts of $\Xi_N$ in dimension $d = \frac{N-1}2$, matching the lower bound from \eqref{div_torus} (and Theorem \ref{thm:net_lat} for $N = p$).

The other mentioned class uses digit-manipulations for their construction. For a detailed account see \cite{DP14}, here we will only describe them to the extend necessary for us. Let $p$ be a prime number, $N = p^n$ be a prime power and let $C_1, \dots, C_d \in [p]_0^{n \times n}$ be $(n \times n)$-matrices. Any $k \in [N]_0$ can be written uniquely as $k = \kappa_0 + \kappa_1 p + \kappa_2 p^2 + \dots + \kappa_{n-1} p^{n-1}$ with $\kappa_0, \kappa_1, \dots, \kappa_{n-1} \in [p]_0$. Determine the matrix-vector products
\begin{align}\label{eq:xis}
	C_i [\kappa_0, \kappa_1, \dots, \kappa_{n-1}]^\top = [\xi_{i,0}^k, \xi_{i,1}^k, \dots, \xi_{i,n-1}^k]^\top
\end{align}
with arithmetic carried out modulo $p$, so that $\xi_{i,j}^k \in [p]_0$ for $j \in [n]_0$, and set
$$
x_i^k = \sum_{j=0}^{n-1} \xi_{i,j}^k p^{j-n} \in \mathbb T.
$$
The points given by
\begin{align}\label{eq:gen_nets}
	\left\{\boldsymbol x^k = (x_1^k, \dots, x_d^k): k \in [N]_0\right\}
\end{align}
are then called \emph{(digital) net} in base $p$ with \emph{generating matrices} $C_1, \dots, C_d$. Constructing good generating matrices often involves various algebraic and number theoretic methods, see e.g. \cite{CS02, Tez93, XN95}.

We are now ready for the construction for Theorem \ref{thm:net_lat}. Let $N = p^n \geq 3$ be a prime power and fix
\begin{align}\label{eq:nu_lambda}
	\nu \coloneqq \frac{p^n-1}{p-1} \quad \text{and} \quad \lambda \coloneqq \frac{p^n - p^{n-1}}{2}.
\end{align}
The construction proceeds in two steps, a net part and a lattice part.

\textit{Step 1, net construction:} Denote by $\operatorname{GF}(p^n)$ the field with $p^n$ elements. Let $\{\beta_0, \beta_1, \dots, \beta_{n-1}\} \subseteq \operatorname{GF}(p^n)$ be a basis of $\operatorname{GF}(p^n)$ over $\operatorname{GF}(p) = \mathbb Z/p\mathbb Z$. We will identify the elements of the latter field with $[p]_0$. Associate any $\gamma \in \operatorname{GF}(p^n)$ to a matrix $C_\gamma \in [p]_0^{n \times n}$, uniquely determined by the relation
\begin{align}\label{eq:assoc_mat}
	C_\gamma [y_0, y_1, \dots, y_{n-1}]^\top = [z_0, z_1, \dots, z_{n-1}]^\top
\end{align}
for $y_0, y_1, \dots, y_{n-1}, z_0, z_1, \dots, z_{n-1} \in [p]_0$ (again arithmetic modulo $p$) if and only if
$$
\gamma \sum_{j=0}^{n-1} y_j \beta_j = \sum_{j=0}^{n-1} z_j \beta_j.
$$
Choose now $\gamma_1, \dots, \gamma_\nu \in \operatorname{GF}(p^n)$ (with $\nu$ as in \eqref{eq:nu_lambda}) such that
\begin{align}\label{eq:proj_reps}
	\{y \gamma_j: y = 1, \dots, p-1, j=1, \dots, \nu\} = \operatorname{GF}(p^n)^\times,
\end{align}
i.e. $\gamma_1, \dots, \gamma_\nu$ is a complete set of representatives of the equivalence classes of the projective space $\operatorname{GF}(p^n)^\times / \operatorname{GF}(p)^\times$. Denote the associated matrices of $\gamma_1, \dots, \gamma_\nu$ as in \eqref{eq:assoc_mat} by $C_1 = C_{\gamma_1}, \dots, C_\nu = C_{\gamma_\nu}$ and let $\boldsymbol x^k = (x_1^k, \dots, x_\nu^k), k \in [N]_0$ be the points of the net construction \eqref{eq:gen_nets} with generating matrices $C_1, \dots, C_\nu$.

For two numbers of the form $a/N$ and $b/N$ with $a, b \in [N]_0$, $a \neq b$ set $v_N(a/N, b/N) \coloneqq \gcd(N, a-b)$ (which equals $p^r$ for some $r \in [n]_0$). Then we have the following.

\begin{lem}\label{lem:net_count}
	With $\boldsymbol x^k = (x_1^k, \dots, x_\nu^k), k \in [N]_0$ as described above, for all $k, k' \in [N]_0, k \neq k'$ and all $r \in [n]_0$ one has
	$$
	\#\{i \in [\nu]: v_N(x_i^{k}, x_i^{k'}) = p^r\} = p^{n-1-r}.
	$$
\end{lem}
\begin{proof}
	Let $k = \sum_{j=0}^{n-1} \kappa_j p^j$ and $k' = \sum_{j=0}^{n-1} \kappa_j' p^j$ be the $p$-adic representations and let $\xi_{i,j}^k, \xi_{i, j}^{k'}$ for $i \in [\nu], j \in [n]$ be as in \eqref{eq:xis}. Then, by construction,
	$$
	v_N(x_i^k, x_i^{k'}) = p^{\max\{s \in [n]_0: \xi_{i,j}^k = \xi_{i, j}^{k'} \text{ for all } j \in [s]_0\}}.
	$$
	Setting $\boldsymbol\kappa \coloneqq [\kappa_0-\kappa_0', \kappa_1-\kappa_1', \dots, \kappa_{n-1}-\kappa_{n-1}']^\top \in [p]_0^n$, the exponent is thus the number of initial zeros of the vector $C_i \boldsymbol\kappa \in [p]_0^n$. However, combining $\boldsymbol\kappa \neq \boldsymbol 0$ and \eqref{eq:proj_reps}, one has $\{y \cdot C_i \boldsymbol\kappa: y=1, \dots, p-1, i = 1, \dots, \nu\} = [p]_0^n \setminus \{\boldsymbol 0\}$. There are exactly $(p-1)p^{n-1-r}$ vectors in $[p]_0^n \setminus \{\boldsymbol 0\}$ with exactly $r \in [n]_0$ initial zeros. Dividing out $p-1$ from the possible scaling factors $y = 1, \dots, p-1$, which do not change the number of initial zeros of the vector, gives the claim.
\end{proof}

\textit{Step 2, lattice construction:} Choose now $g_1, \dots, g_\lambda \in [N]_0$ (with $\lambda$ as in \eqref{eq:nu_lambda}) such that
\begin{align*}
	& \{g_1, N-g_1, g_2, N-g_2, \dots, g_\lambda, N-g_\lambda\} \\
	& \qquad = \{k=1, \dots, N-1: \gcd(k, p) = 1\}.
\end{align*}
With $\boldsymbol x^k = (x_1^k, \dots, x_\nu^k)$, $k \in [N]_0$ from the net construction above, set finally
\begin{align}
	\begin{split}\label{eq:construction}
		\mathcal P = \big\{\boldsymbol y^k = \big( & \{x_1^k g_1\}, \dots, \{x_\nu^k g_1\}, \{x_1^k g_2\}, \dots, \{x_\nu^k g_2\},  \\
		& \dots, \{x_1^k g_\lambda\}, \dots, \{x_\nu^k g_\lambda\}\big): k \in [N]_0\big\}
	\end{split}
\end{align}
(recall the fractional part $\{x\}$ of $x \in \mathbb R$). This is an $N$-element point set in the torus $\mathbb T^d$ of dimension
$$
d = \nu \lambda = \frac{p^{n-1} (p^n-1)}2 = \frac{N(N-1)}{2p}.
$$
We claim that it is an equilateral lift of $\Xi_N \subseteq \mathbb T$, giving Theorem \ref{thm:net_lat}.

\begin{proof}[Proof of Theorem \ref{thm:net_lat}]
	Let $t \in \mathbb N$ with $1 \leq t \leq N/2$ and write $t = p^r s$ for some $r \in [n]_0$ and $s \in \mathbb N, \gcd(p, s) = 1$. With $\mathcal P = \{\boldsymbol y^k: k \in [N]_0\}$ as in \eqref{eq:construction}, we need to show that
	$$
	c_{k\ell}(t) \coloneqq \#\{(i, j) \in [\nu] \times [\lambda]: \delta(\{x_i^k g_j\}, \{x_i^\ell g_j\}) = t/N\}
	$$
	is independent of $k, \ell \in [N]_0, k \neq \ell$. Fix $k, \ell \in [N]_0, k \neq \ell$. For $i \in [\nu]$ let $w_i \in \mathbb Z, \gcd(p, w_i) = 1$ be given by
	$$
	x_i^k-x_i^\ell = \frac{w_i v_N(x_i^k, x_i^\ell)}N.
	$$
	Now $\delta(\{x_i^k g_j\}, \{x_i^\ell g_j\}) = t/N$ is equivalent to the relation
	\begin{align}\label{eq:pre_cong}
		w_i v_N(x_i^k, x_i^\ell) g_j = q N \pm t
	\end{align}
	for some $q \in \mathbb Z$. Since $p^r$ is the highest power of $p$ dividing the right-hand side, $\gcd(p, w_i) = \gcd(p, g_j) = 1$ and $v_N(x_i^k, x_i^\ell)$ is a power of $p$, we get
	$$
	v_N(x_i^k, x_i^\ell) = p^r.
	$$
	Take an arbitrary $i \in [\nu]$ with this property, of which there are $p^{n-1-r}$ by Lemma \ref{lem:net_count}. Dividing \eqref{eq:pre_cong} by $p^r$ and considering modulo $p^{n-r}$, we get
	$$
	g_j \equiv \pm s w_i^{-1} \pmod{p^{n-r}},
	$$
	where $w_i^{-1}$ is the inverse of $w_i$ modulo $p^{n-r}$, existing since $\gcd(p, w_i) = 1$. By construction, there are
	$$
	p^r \times \begin{cases}
		1, & t < \frac N2, \\
		\frac12, & t = \frac N2
	\end{cases}
	$$
	indices $j \in [\lambda]$ fulfilling this congruence. We then arrive at
	$$
	c_{k\ell}(t) = p^{n-1} \times \begin{cases}
		1, & t < \frac N2, \\
		\frac12, & t = \frac N2,
	\end{cases}
	$$
	which is independent of $k$ and $\ell$, as desired.
\end{proof}

\section{Product of spheres}

Let us conclude with a short look at the corresponding problem of constructing equilateral lifts in $(S^{n-1})^d$, where $S^{n-1} \subseteq \mathbb R^n$ is the $(n-1)$-dimensional sphere equipped with the chordal distance $\|\boldsymbol x-\boldsymbol y\|_2, \boldsymbol x, \boldsymbol y \in S^{n-1}$ inherited from the Euclidean norm $\|\cdot\|_2$ in $\mathbb R^n$. Optimal point sets in the sphere are described in \cite{CK07} and include the vertices of the icosahedron, the minimum-norm non-zero vectors of the $E_8$ and Leech lattice and $2$-distance sets derived from spectral properties of special strongly regular graphs (see \cite{CGS78}). We focus on lifting the $2n$ vertices of the \emph{cross polytope}
$$
\mathcal G_n \coloneqq \{\pm \boldsymbol e_i: i \in [n]\},
$$
where the $\boldsymbol e_i$ form an orthonormal basis in $\mathbb R^n$.

\begin{thm}
	The vertices of the cross polytope $\mathcal G_n \subseteq S^{n-1}$ admit an equilateral lift $\mathcal H_n \subseteq (S^{n-1})^{2n-1}$.
\end{thm}

\begin{proof}
	Consider the complete graph $K_{2n} = ([2n], E_{2n})$ on $2n$ vertices with edge set $E_{2n}$. One can partition $E_{2n}$ into $2n-1$ perfect matchings $M_1, \dots, M_{2n-1}$ \cite[Ex. 5.1.5]{BM08}. For $i \in [2n-1]$ let $\phi_i: [2n] \rightarrow \mathcal G_n$ be a bijection such that $\phi_i(k_1) = -\phi_i(k_2)$ if $\{k_1, k_2\} \in M_i$. We claim that
	$$
	\mathcal H_n \coloneqq \left\{\boldsymbol\phi^k = (\phi_1(k), \dots, \phi_{2n-1}(k)): k \in [2n]\right\}
	$$
	is the desired equilateral lift. Indeed, for $k, \ell \in [2n], k \neq \ell$ there is a unique $i \in [2n-1]$ with $\{k, \ell\} \in M_i$ and consequently a unique $i \in [2n-1]$ with $\phi_i(k) = -\phi_i(\ell)$. Thus, since $\|\boldsymbol x - \boldsymbol y\|_2 = 2$ for $\boldsymbol x, \boldsymbol y \in \mathcal G_n$ if and only if $\boldsymbol x = - \boldsymbol y$ and otherwise $\|\boldsymbol x - \boldsymbol y\|_2 = \sqrt2$ for all $\boldsymbol x, \boldsymbol y \in \mathcal G_n, \boldsymbol x \neq \pm \boldsymbol y$, the multiset of chordal distances between $\boldsymbol\phi^k$ and $\boldsymbol\phi^\ell$ is $\{2, \sqrt2, \sqrt2, \dots, \sqrt2\}$, independent of the choice of $k \neq \ell$.
\end{proof}

We leave it to the reader to show, using Theorem \ref{thm:div_cond}, that $d = 2n-1$ is the smallest dimension admitting an equilateral lift of $\mathcal G_n$.

\section*{Acknowledgment}

The author would like to thank Noga Alon for fruitful discussions and pointing out \cite{KLP17} and \cite{Yu26}.

\section*{Disclosure of the use of AI}

All presented statements and proofs are original to the author. The document is entirely human written. LLMs were only used to double-check the precise bound in Theorem \ref{thm:2_wise_bound}.

\end{document}